\documentclass[11pt,a4paper]{article}
\usepackage{lmodern}
\usepackage{amsmath,amssymb,amsthm,mathtools}
\usepackage{microtype}
\usepackage{needspace,etoolbox}
\usepackage{hyperref}
\usepackage{xcolor}
\usepackage[
paperwidth=7in,
paperheight=10in,
left=0.75in,
right=0.75in,
top=0.75in,
bottom=0.75in
]{geometry}

\newtheorem{theorem}{Theorem}[section]
\newtheorem{lemma}[theorem]{Lemma}
\newtheorem{proposition}[theorem]{Proposition}
\newtheorem{corollary}[theorem]{Corollary}
\newtheorem{conjecture}[theorem]{Conjecture}

\theoremstyle{definition}

\theoremstyle{remark}

\numberwithin{equation}{section}

\newcommand{\Cross}[1]{\mathcal{C}_{#1}^{*}}

\BeforeBeginEnvironment{lemma}{\Needspace{9\baselineskip}}
\BeforeBeginEnvironment{proposition}{\Needspace{8\baselineskip}}
\BeforeBeginEnvironment{corollary}{\Needspace{9\baselineskip}}

\allowdisplaybreaks[2]
\begin{document}

\title{Equality in the centrally symmetric lower bound theorem}

\author{
WENLE SHI
\qquad
LIJIE WANG\thanks{
Corresponding author.\\
E-mail addresses:
\texttt{shi-wenle@hotmail.com} (W. Shi);
\texttt{lijiewang26@hotmail.com} (L. Wang).
}
\\[0.5em]
{\small School of Mathematical Sciences,
Dalian University of Technology}
\\
{\small Dalian 116024, P. R. China}
}

\date{}

\maketitle

\begin{abstract}
For a $(d-1)$-dimensional simplicial complex $\Delta$, let
$g_2(\Delta)=f_1(\Delta)-df_0(\Delta)+\binom{d+1}{2}$,
where $f_0(\Delta)$ and $f_1(\Delta)$ denote the numbers of
vertices and edges of $\Delta$, respectively.
Klee, Nevo, Novik, and Zheng conjectured that every centrally
symmetric normal $(d-1)$-pseudomanifold $\Delta$ with $d\geq4$
satisfies $g_2(\Delta)\geq\binom{d}{2}-d$, with equality if
and only if $\Delta$ is the boundary complex of a centrally
symmetric $d$-polytope obtained from the $d$-dimensional
cross-polytope by symmetric stackings.
Cruickshank, Jackson, and Tanigawa proved the inequality
in this conjecture.
In this paper, we establish the conjectured characterization
of the equality case, thereby settling the conjecture.
\end{abstract}



\section{Introduction}\label{sec:introduction}

A \emph{simplicial complex} $K$ on a vertex set $V=V(K)$ is a nonempty collection of subsets of $V$ closed under inclusion such that $\{v\}\in K$ for every $v\in V$.
The elements of $K$ are called \emph{faces}.
The \emph{dimension} of a face $\sigma\in K$ is $\dim\sigma=|\sigma|-1$, and the dimension $\dim K$ of $K$ is the maximum of the dimensions of its faces.
The maximal faces of $K$ with respect to inclusion are called \emph{facets}.
We say that $K$ is \emph{pure} if all its facets have the same dimension.
The simplicial complex consisting of all subsets of a finite set $V$ is called the \emph{simplex} on $V$, and its \emph{boundary} consists of all proper subsets of $V$.
A simplex on $r+1$ vertices is called an \emph{$r$-simplex}.
For a finite set $W$, we denote its simplex by $2^W$
and its boundary complex by $\partial W=2^W\setminus\{W\}$.
Throughout this paper, all simplicial complexes are finite.
We refer the reader to~\cite[Section~2.1]{KNNZ} for further details.

Let $K$ be a $(d-1)$-dimensional simplicial complex with $d\geq2$.
For $-1\leq i\leq d-1$, let $f_i(K)$ denote the number of $i$-dimensional faces of $K$ (see~\cite[Section~2]{NZ}).
In particular, $f_0(K)$ and $f_1(K)$ denote the numbers of vertices and edges of $K$, respectively.
Following~\cite[Eq.~(1.1)]{CJT25}, define
\begin{equation}\label{eq:gdef}
g_2(K)=f_1(K)-df_0(K)+\binom{d+1}{2}.
\end{equation}
For convenience, write $b_d=\binom{d}{2}-d$.
For a face $\sigma$ of a simplicial complex $K$,
its \emph{link} in $K$ is defined by
\[
\operatorname{lk}_K(\sigma)
=\{\tau\in K:\sigma\cap\tau=\varnothing,\
\sigma\cup\tau\in K\}.
\]
For a vertex $v$ of $K$, we write
$\operatorname{lk}_K(v)$ instead of
$\operatorname{lk}_K(\{v\})$
(see~\cite[Section~2.1]{KNNZ}).

A pure simplicial complex $K$ is said to be \emph{strongly connected} if any two facets of $K$ can be joined by a sequence of facets such that consecutive facets intersect in a face of codimension one in $K$.
For $d\geq2$, a pure $(d-1)$-dimensional simplicial complex is called a \emph{weak pseudomanifold} if each $(d-2)$-face is contained in exactly two facets.
A strongly connected weak pseudomanifold is called a \emph{pseudomanifold}.
A simplicial complex is called \emph{connected}
if any two of its vertices can be joined
by an edge path.
A $(d-1)$-dimensional weak pseudomanifold is called a \emph{normal pseudomanifold} if the link of each face of dimension at most $d-3$ is connected.
Since $\varnothing\in K$ and
$\operatorname{lk}_K(\varnothing)=K$,
every normal pseudomanifold is connected.
We refer the reader to~\cite[Section~2]{BD} for further details.

Throughout this paper, homology is taken
over a fixed field $\mathbb K$.
A pure $r$-dimensional simplicial complex $K$
is called a \emph{homology manifold without boundary}
if
\[
\widetilde H_i(\operatorname{lk}_K(\sigma);\mathbb K)
\cong
\widetilde H_i(S^{r-|\sigma|};\mathbb K)
\]
for every nonempty face $\sigma\in K$ and every $i$,
where $S^j$ denotes the $j$-dimensional sphere,
with the usual convention for the $(-1)$-sphere.
If the above condition also holds for
$\sigma=\varnothing$, then $K$ is called a
\emph{homology sphere}
(see~\cite[Section~2.1]{Zheng}).

Let $K$ be a $(d-1)$-dimensional weak pseudomanifold,
let $F$ be a facet of $K$, and let $v\notin V(K)$.
The \emph{stellar subdivision} of $K$ at $F$ is
the pure simplicial complex on $V(K)\cup\{v\}$
whose facets consist of all facets of $K$ other
than $F$, together with the sets $\sigma\cup\{v\}$
for all $(d-2)$-faces $\sigma$ of $F$.
This operation is also called \emph{stacking}
on the facet $F$.

A simplicial complex whose geometric
realisation is homeomorphic to the
$r$-dimensional sphere $S^r$ is called
a \emph{simplicial $r$-sphere}.
A $d$-polytope is a $d$-dimensional
convex hull of finitely many points. We write conv for the convex hull. 
A $d$-polytope $P$ is called \emph{simplicial} if all its proper faces are geometric simplices.
The vertex sets of the proper faces of a simplicial $d$-polytope $P$ form a simplicial $(d-1)$-sphere, called the \emph{boundary complex} of $P$ and denoted by $\partial P$ (see~\cite[Section~2.1]{KNNZ}).

A $d$-polytope $P\subseteq\mathbb R^d$ is
\emph{centrally symmetric} (cs, for short)
if $P=-P$.
A simplicial complex $\Delta$ is
\emph{centrally symmetric} if its vertex set
is equipped with an involution $v\mapsto\bar v$
satisfying
\[
\overline{\bar v}=v,\qquad \bar v\neq v
\]
for every $v\in V(\Delta)$, such that
$\bar\sigma\in\Delta$ and $\bar\sigma\neq\sigma$
for every nonempty face $\sigma\in\Delta$,
where $\bar W=\{\bar v:v\in W\}$ for
$W\subseteq V(\Delta)$.
The vertices $v$ and $\bar v$ are called
\emph{antipodal vertices}, and the nonempty faces
$\sigma$ and $\bar\sigma$ are called
\emph{antipodal faces}.
Throughout this paper, the involution is
regarded as part of the structure of $\Delta$.

Let
$
\Cross{d}=\operatorname{conv}\{\pm e_1,\ldots,\pm e_d\}
$
be the $d$-dimensional \emph{cross-polytope}, where $e_1,\ldots,e_d$ are the standard basis vectors of $\mathbb R^d$.
We refer the reader to~\cite[Section~2.1]{KNNZ} for further details.

The \emph{symmetric stacking} operation on a cs simplicial $d$-polytope consists of attaching $d$-simplices along antipodal pairs of facets (see~\cite[Section~1]{KNNZ}).
For a cs simplicial complex, the corresponding operation consists of stellar subdivisions at two antipodal facets, with the two new vertices paired by the involution.

It follows from Stanley's lower bound theorem~\cite[Theorem~4.1]{Stanley} that every cs simplicial $d$-polytope $P$ with $d\geq4$ satisfies
$
g_2(\partial P)\geq b_d.
$
Sanyal, Werner, and Ziegler~\cite[Theorem~2.1]{SWZ} obtained the corresponding inequality by means of rigidity as part of a more general lower bound for cs polytopes.
Klee, Nevo, Novik, and Zheng~\cite[Theorem~1.1]{KNNZ} showed that a cs simplicial $d$-polytope $P$ with $d\geq4$ satisfies $g_2(\partial P)=b_d$ if and only if $P$ can be obtained from $\Cross{d}$ by symmetric stacking.
They further proposed the following conjecture.
\begin{conjecture}[{\cite[Conjecture~8.1]{KNNZ}}]
\label{conj:original}
Let $\Delta$ be a cs simplicial complex of dimension $d-1 \ge 3$. Assume further that $\Delta$ is a homology sphere (or a connected homology manifold or even a normal pseudomanifold). Then
\[
g_2(\Delta) \ge \binom{d}{2} - d.
\]
Furthermore, equality holds if and only if $\Delta$ is the boundary complex of a cs $d$-polytope obtained from the cross-polytope $C_d^*$ by symmetric stacking.
\end{conjecture}

Let $\mathbb F_2$ denote the field with two elements.
When discussing cycles and circuits, we identify
a pure $k$-dimensional simplicial complex $K$
with the set of its $k$-faces.
We say that $K$ is a \emph{simplicial $k$-cycle}
if every $(k-1)$-face of $K$ is contained in
an even number of $k$-faces of $K$.
A \emph{simplicial $k$-circuit} is a nonempty
simplicial $k$-cycle for which no nonempty proper
subset of its $k$-faces is a simplicial $k$-cycle.
Equivalently, a simplicial $k$-circuit is a minimal
nonzero $k$-cycle over $\mathbb F_2$
(see~\cite[Section~3]{CJT25}).

In the terminology of~\cite[Section~5]{CJT25}, a simplicial complex $K$ equipped with a free simplicial involution $*$ is called a \emph{$\mathbb Z_2$-symmetric simplicial complex}.
Thus $\mathbb Z_2$-symmetric simplicial complexes are precisely cs simplicial complexes.
Cruickshank, Jackson, and Tanigawa established the inequality in Conjecture~\ref{conj:original} in the more general setting of cs simplicial circuits.

\begin{theorem}[{\cite[Theorem~6.2 and Corollary~6.3]{CJT25}}]\label{thm:cs-lower-bound}
Let $\Delta$ be a cs simplicial $(d-1)$-circuit with $d\geq3$.
Then
\[
g_2(\Delta)\geq b_d=\binom{d}{2}-d.
\]
In particular, the inequality holds for every cs $(d-1)$-pseudomanifold.
\end{theorem}

The following theorem settles the remaining equality case for normal pseudomanifolds (see~\cite[Section~7.2]{CJT25}).
\begin{theorem}\label{thm:main}
Let $d\geq 4$, and let $\Delta$ be a cs normal
$(d-1)$-pseudomanifold with a specified involution.
Then
\[
g_2(\Delta)=b_d
\]
if and only if $\Delta$ is obtained from $\partial\Cross d$
by a sequence of symmetric stackings.
Moreover, the characterization respects the specified involution,
and every equality complex admits a cs convex polytopal realisation.
\end{theorem}

Every homology sphere is a connected homology
manifold without boundary, and every connected
homology manifold without boundary is a normal
pseudomanifold. Moreover, every normal
pseudomanifold is a simplicial circuit.
Consequently, Theorem~\ref{thm:cs-lower-bound} establishes the inequality
in Conjecture~\ref{conj:original}, while Theorem~\ref{thm:main} characterizes
the equality case. Thus, Conjecture~\ref{conj:original} follows
from Theorems~\ref{thm:cs-lower-bound} and~\ref{thm:main}.

This paper is organized as follows.
In Section~\ref{sec:matrix} we study rigidity and antipodal pairs in face links.
In Section~\ref{sec:core} we reduce the proof to complexes with $(d+1)$-connected graphs and exclude $(d-1)$-vertex separators in their vertex links.
In Section~\ref{sec:classification} we complete the proof of the main theorem.
\section{Rigidity and face links}\label{sec:matrix}

In this section we establish a rigidity inequality
and apply it to study antipodal pairs in face links.
The graph $G(K)$ of a simplicial complex $K$ has the same vertices and edges as $K$.
For a graph $H$, we also write $f_0(H)=|V(H)|$ and $f_1(H)=|E(H)|$.
We refer the reader to~\cite[Section~2]{BD} for the graph convention.
We first record two known results.

By~\cite[Lemma~2.1]{BD}, every normal pseudomanifold is a pseudomanifold, so the following result applies.

\begin{lemma}[{\cite[Lemma~3.2]{CJT24}}]\label{lem:normal-circuit}
Let $K$ be a $(d-1)$-pseudomanifold for some $d\geq2$.
Then $K$ is a simplicial $(d-1)$-circuit.
\end{lemma}

A simplicial complex is called a
\emph{stacked $(d-1)$-sphere} if it is obtained
from the boundary of a $d$-simplex by a finite
sequence of stellar subdivisions at facets
(see~\cite[Section~4, Definition~4.1]{BD}).

Barnette~\cite{Barnette} proved the lower bound theorem for simplicial polytopes.
Kalai~\cite{Kalai} and Tay~\cite{Tay} extended the lower bound theorem by means of rigidity.
Bagchi and Datta~\cite{BD} gave a combinatorial proof of the lower bound theorem for normal pseudomanifolds, including the equality case.
In particular, every normal pseudomanifold $K$ of dimension at least two satisfies $g_2(K)\geq0$.
If $\dim K\geq3$, then equality holds if and only if $K$ is a stacked sphere.

It follows from Fogelsanger's rigidity theorem~\cite{Fogelsanger} that $g_2(K)\geq0$ for any simplicial circuit $K$ of dimension at least two.
Cruickshank, Jackson, and Tanigawa~\cite[Theorem~1.5]{CJT24} further characterized the simplicial circuits attaining equality.

\begin{lemma}[{\cite[Theorem~1.5]{CJT24}}]\label{lem:ordinary-bound}
Let $G$ be the graph of a simplicial $(d-1)$-circuit $K$ for some $d\geq3$.
Then $G$ satisfies
\begin{equation}\label{eq:ordinary}
|E(G)|\geq d|V(G)|-\binom{d+1}{2},
\end{equation}
and equality holds if and only if $K$ is a stacked $(d-1)$-sphere or $d=3$ and $G$ is planar.
\end{lemma}

A graph drawn in Euclidean space with straight line edges is called a \emph{(bar-joint) framework} and denoted by a pair $(G,p)$ of the graph $G$ and the point configuration $p:V(G)\to\mathbb R^d$.
We will also refer to $(G,p)$ as a \emph{realisation} of $G$ in $\mathbb R^d$.

An \emph{infinitesimal motion} of a framework $(G,p)$ is a map $u:V(G)\to\mathbb R^d$ satisfying
\begin{equation}\label{eq:motion}
(p(x)-p(y))\cdot(u(x)-u(y))=0\qquad(xy\in E(G)).
\end{equation}
For a skew-symmetric matrix $A$ and $z\in\mathbb R^d$, it is not difficult to check that $u$ defined by $u(v)=Ap(v)+z$ $(v\in V(G))$ is an infinitesimal motion of $(G,p)$.
Such an infinitesimal motion is called \emph{trivial}.
The framework $(G,p)$ is \emph{infinitesimally rigid} if every infinitesimal motion of $(G,p)$ is trivial.
We say that the graph $G$ is \emph{rigid} in $\mathbb R^d$ if $G$ has an infinitesimally rigid realisation in $\mathbb R^d$.

Since \eqref{eq:motion} is a system of linear equations in $u$, we can represent it by a matrix of size $|E(G)|\times d|V(G)|$.
This matrix is called the \emph{rigidity matrix} $R(G,p)$ of $(G,p)$.
The rows of $R(G,p)$ are indexed by edges of $G$.
In addition, for each vertex $v\in V(G)$, we have a corresponding set of $d$ columns.
For an edge $xy\in E(G)$, the corresponding row of $R(G,p)$ has the $d$-dimensional row vector $p(x)-p(y)$ in the column block corresponding to $x$ and $p(y)-p(x)$ in the column block corresponding to $y$.
All other entries of the row are zero (\cite[Section~2.1]{CJT25}).

Let $K$ be a cs simplicial complex with the involution $v\mapsto\bar v$, and let $G=G(K)$.
Let $\Gamma$ be a point group of $\mathbb R^d$ of order two, that is, a subgroup of the orthogonal group $O(d)$ of order two.
We choose orthonormal coordinates in which the non-identity element of $\Gamma$ is represented by a diagonal matrix with diagonal entries in $\{1,-1\}$.
A \emph{$\Gamma$-framework} is a framework $(G,p)$ satisfying $p(\bar v)=\gamma(p(v))$ for all $v\in V(G)$, where $\gamma$ is the non-identity element of $\Gamma$.
We also refer to a $\Gamma$-framework $(G,p)$ as a \emph{$\Gamma$-symmetric realisation} of $G$.
We say that $G$ is \emph{$\Gamma$-rigid} if it has an infinitesimally rigid $\Gamma$-symmetric realisation.
A $\Gamma$-framework $(G,p)$ is called \emph{generic} if the transcendence degree of the set of coordinates of all the points in $p(V(G))$ over $\mathbb Q$ is $d|V(G)|/2$.
Thus $G$ is $\Gamma$-rigid if and only if every generic $\Gamma$-symmetric realisation of $G$ is infinitesimally rigid.
We refer the reader to~\cite[Section~2.2]{CJT25} for further details.

\begin{lemma}[{\cite[Theorem~5.11]{CJT25}}]\label{lem:cs-rigidity}
Let $K$ be a cs simplicial $(d-1)$-circuit with $d\geq3$.
Then $G(K)$ is $\Gamma$-rigid in $\mathbb R^d$ if either $d\geq4$ or $d=3$ and $\Gamma$ is not the half-turn rotation group.
\end{lemma}

Taking $\Gamma=\{I_d,-I_d\}$ in Lemma~\ref{lem:cs-rigidity}, where $I_d$ denotes the identity matrix of order $d$, we see that every generic cs realisation of $G(K)$ in $\mathbb R^d$ is infinitesimally rigid.

Throughout this section, let $\Delta$ be as in Theorem~\ref{thm:main} with $g_2(\Delta)=b_d$.
By the definition of $g_2(\Delta)$, we have
\begin{equation}\label{eq:edgecount}
f_1(\Delta)=df_0(\Delta)-2d.
\end{equation}
Let $(G(\Delta),p)$ be a generic $\Gamma$-framework with $\Gamma=\{I_d,-I_d\}$.
By Lemmas~\ref{lem:normal-circuit} and~\ref{lem:cs-rigidity}, $(G(\Delta),p)$ is infinitesimally rigid.
Since $\{v,\bar v\}\notin\Delta$, every facet contains $d$ vertices from distinct antipodal pairs.
Thus a facet and its antipodal facet are disjoint, and $f_0(\Delta)\geq2d$.
By genericity, any set of at most $d$ position vectors corresponding to vertices from distinct antipodal pairs is linearly independent.
Hence the points of each facet are affinely independent and $p(V(\Delta))$ spans $\mathbb R^d$.

A subgraph $H$ of $G(\Delta)$ is called \emph{cs} if it is invariant under the given involution.
For a cs subgraph $H$, let $R_{\rm ev}(H)$ denote the matrix obtained from $R(H,p)$ by imposing $u(\bar v)=u(v)$ for all $v\in V(H)$ and retaining one row from each pair of antipodal edges. 
Choose one representative from each antipodal vertex pair and use its $d$ velocity coordinates as the
variables for the pair. In the original rigidity matrix, the two column blocks corresponding to an antipodal
vertex pair are therefore added before retaining one row from each antipodal edge pair.
Since $p(\bar v)=-p(v)$ and $u(\bar v)=u(v)$, the equations corresponding to antipodal edges differ only in sign.
Thus $R_{\rm ev}(H)$ has $f_1(H)/2$ rows and $df_0(H)/2$ columns.
This is the restriction to antisymmetric motions in the proof of~\cite[Lemma~2.2]{CJT25} for the point-inversion group.

\begin{lemma}\label{lem:sparsity}
Let $H$ be a cs subgraph of $G(\Delta)$ with $V(H)\neq\varnothing$.
Then the rows of $R_{\rm ev}(H)$ are linearly independent and
\begin{equation}\label{eq:sparsity}
f_1(H)\leq df_0(H)-2d.
\end{equation}
\end{lemma}

\begin{proof}
Since $(G(\Delta),p)$ is infinitesimally rigid, every infinitesimal motion is of the form $u(v)=Ap(v)+z$, where $A$ is skew-symmetric and $z\in\mathbb R^d$.
The condition $u(\bar v)=u(v)$ implies that
$
Ap(v)=-Ap(v),
$
and hence $Ap(v)=0$ for all $v\in V(\Delta)$.
Since $p(V(\Delta))$ spans $\mathbb R^d$, we have $A=0$.
Thus the kernel of $R_{\rm ev}(G(\Delta))$ consists precisely of translations.
By~\eqref{eq:edgecount}, we have
\[
\operatorname{rank}R_{\rm ev}(G(\Delta))
=\frac{df_0(\Delta)}{2}-d
=\frac{f_1(\Delta)}{2}.
\]
Hence the rows of $R_{\rm ev}(G(\Delta))$ are linearly independent.

Choose the representatives of antipodal edges in $H$ consistently with those in $G(\Delta)$.
Then $R_{\rm ev}(H)$ is obtained from $R_{\rm ev}(G(\Delta))$ by deleting the rows corresponding to edges outside $H$ and the resulting zero columns corresponding to vertices outside $H$.
Thus its rows are also linearly independent.
Since $R_{\rm ev}(H)$ has $df_0(H)/2$ columns and its kernel contains the $d$-dimensional space of translations, we have
\[
\frac{f_1(H)}{2}
=\operatorname{rank}R_{\rm ev}(H)
\leq\frac{df_0(H)}{2}-d.
\]
This proves~\eqref{eq:sparsity}.
\end{proof}
For a face $\sigma$ of a simplicial complex $K$,
its \emph{star} in $K$ is defined by
\[
\operatorname{st}_K(\sigma)
=\{\tau\in K:\sigma\cup\tau\in K\}.
\]
For a vertex $v$ of $K$, we write
$\operatorname{st}_K(v)$ instead of
$\operatorname{st}_K(\{v\})$.
For two simplicial complexes $K_1$ and $K_2$ with disjoint vertex sets, their \emph{join} is the simplicial complex
$
K_1*K_2=\{\sigma_1\cup\sigma_2:\sigma_1\in K_1,\ \sigma_2\in K_2\}.
$
When $K_1=\{\varnothing,\{x\}\}$, we denote the join by $x*K_2$ and call it the \emph{cone} over $K_2$ (see~\cite[Section~2.1]{KNNZ}).
In a join, a face $\sigma$ is identified with the simplex on $\sigma$.
It follows from the definitions of star and link that
$
\operatorname{st}_K(\sigma)=\sigma*\operatorname{lk}_K(\sigma).
$ 
For a subcomplex $L$ of a cs simplicial complex
$\Delta$, we write
$\bar L=\{\bar\sigma:\sigma\in L\}$.
\begin{lemma}\label{lem:overlap}
Let $\sigma$ be a nonempty face of $\Delta$ with $d-|\sigma|\geq3$.
Let $L=\operatorname{lk}_\Delta(\sigma)$, $S=\operatorname{st}_\Delta(\sigma)$ and $I=S\cap\bar S$.
Suppose that $V(L)$ contains exactly $c$ antipodal pairs with $c\leq d$.
Then
\begin{equation}\label{eq:overlap}
g_2(L)\leq\frac{f_1(I)}{2}-\binom{c+1}{2}.
\end{equation}
\end{lemma}

\begin{proof}
Since no edge of $\Delta$ joins two antipodal vertices, we have $\sigma\cap V(\bar S)=\bar\sigma\cap V(S)=\varnothing$.
Hence $I=L\cap\bar L$ and $f_0(I)=2c$.
Let $H=G(S)\cup G(\bar S)$.
Clearly, $H$ is a cs subgraph of $G(\Delta)$ and
\[
f_0(H)=2f_0(S)-2c,\qquad f_1(H)=2f_1(S)-f_1(I).
\]
Thus $R_{\rm ev}(H)$ has $d(f_0(S)-c)$ columns and $f_1(S)-f_1(I)/2$ rows.

Let $z\in\mathbb R^d$ and let $A$ be a skew-symmetric matrix satisfying $Ap(x)=0$ for all $x\in V(I)$.
Define
\[
u(x)=
\begin{cases}
Ap(x)+z,&x\in V(S),\\
-Ap(x)+z,&x\in V(\bar S).
\end{cases}
\]
Since $Ap(x)=0$ for all $x\in V(I)$, the map $u$ is well defined.
Clearly, $u$ is an infinitesimal motion of $(H,p)$ and satisfies $u(\bar x)=u(x)$.

By genericity, the vectors in $p(V(I))$ span a $c$-dimensional subspace of $\mathbb R^d$.
Since $A$ vanishes on this subspace and is skew-symmetric, its restriction to the orthogonal complement determines $A$.
Thus the space of such matrices has dimension $\binom{d-c}{2}$.

Suppose that $u=0$.
For any two vertices $x$ and $y$ of a facet of $S$, we have $A(p(x)-p(y))=0$.
Since the points of this facet are affinely independent, $A$ vanishes on a $(d-1)$-dimensional subspace of $\mathbb R^d$.
Hence $\operatorname{rank}A\leq1$.
Recall that the rank of a real skew-symmetric matrix is even.
It follows that $A=0$ and hence $z=0$.
Therefore the map from $(A,z)$ to $u$ is injective, and
\[
\dim\ker R_{\rm ev}(H)\geq d+\binom{d-c}{2}.
\]
By Lemma~\ref{lem:sparsity}, we have
\begin{equation}\label{eq:rankbound}
f_1(S)-\frac{f_1(I)}{2}
=\operatorname{rank}R_{\rm ev}(H)
\leq d(f_0(S)-c)-d-\binom{d-c}{2}.
\end{equation}

On the other hand, since $S=\sigma*L$, we have
\[
f_0(S)=f_0(L)+|\sigma|,\qquad
f_1(S)=f_1(L)+|\sigma|f_0(L)+\binom{|\sigma|}{2}.
\]
Note that $\dim L=d-|\sigma|-1$.
It follows that
\[
f_1(S)-df_0(S)+\binom{d+1}{2}
=f_1(L)-(d-|\sigma|)f_0(L)+\binom{d-|\sigma|+1}{2}=g_2(L).
\]
Hence by~\eqref{eq:rankbound},
\[
g_2(L)
\leq\frac{f_1(I)}{2}-dc-d-\binom{d-c}{2}+\binom{d+1}{2}
=\frac{f_1(I)}{2}-\binom{c+1}{2},
\]
as desired.
\end{proof}
Recall that the link of a face in a normal pseudomanifold is again a normal pseudomanifold whenever it has positive dimension (see~\cite[Section~2]{BD}).
The following proposition is related to~\cite[Proposition~7.1]{KNNZ}.

\begin{proposition}\label{prop:gap}
Let $\sigma$ be a nonempty face of $\Delta$ with $t=d-|\sigma|\geq3$.
Let $c_\sigma$ denote the number of antipodal pairs in $V(\operatorname{lk}_\Delta(\sigma))$.
Then
\[
c_\sigma=0\quad\text{or}\quad c_\sigma\geq t.
\]
Furthermore, if $c_\sigma=0$, then $g_2(\operatorname{lk}_\Delta(\sigma))=0$.
\end{proposition}

\begin{proof}
Suppose that $0<c_\sigma<t$ for some nonempty face $\sigma$ of $\Delta$ with $t=d-|\sigma|\geq3$.
Choose such a face $\sigma$ with $c=c_\sigma$ minimal, and let $L=\operatorname{lk}_\Delta(\sigma)$ and $I=L\cap\bar L$.
Since $L$ is a normal $(t-1)$-pseudomanifold with $t\geq3$, it follows from Lemmas~\ref{lem:normal-circuit} and~\ref{lem:ordinary-bound} that $g_2(L)\geq0$.
On the other hand, the vertex set of $I$ consists of $c$ antipodal pairs, and there are at most four edges between any two distinct pairs.
Since $c<t\leq d-1$, Lemma~\ref{lem:overlap} gives
\begin{equation}\label{eq:paircount}
\binom{c+1}{2}\leq\frac{f_1(I)}{2}\leq2\binom{c}{2}.
\end{equation}
Hence $c\geq3$.

By~\eqref{eq:paircount}, $f_1(I)/2\geq\binom{c+1}{2}>\binom c2$.
Thus some two antipodal pairs $\{a,\bar a\}$ and $\{b,\bar b\}$ are joined by two edge orbits, hence by all four possible edges.
For $\sigma'=\sigma\cup\{a\}$, the link $\operatorname{lk}_\Delta(\sigma')=\operatorname{lk}_L(a)$ contains $b,\bar b$ and excludes $a,\bar a$.
Consequently,
\[
1\leq c_{\sigma'}\leq c-1<t-1=d-|\sigma'|.
\]
Since $t>c\geq3$, we have $t-1\geq3$, contradicting the minimality of $c$.

Finally, suppose that $c_\sigma=0$.
Then $\operatorname{lk}_\Delta(\sigma)\cap\operatorname{lk}_\Delta(\bar\sigma)$ has no vertices.
By Lemmas~\ref{lem:normal-circuit}, \ref{lem:ordinary-bound} and~\ref{lem:overlap}, we have
\[
0\leq g_2(\operatorname{lk}_\Delta(\sigma))\leq0.
\]
This completes the proof.
\end{proof}
\section{Separators and vertex links}\label{sec:core}\label{sec:split}
In this section we reduce the proof of Theorem~\ref{thm:main} to the case where $G(\Delta)$ is $(d+1)$-connected.
We then show that the graph of each vertex link has no $(d-1)$-vertex separator.

If $K$ is a pure $(d-1)$-dimensional simplicial complex, then the $(d-2)$-faces of $K$ are called \emph{ridges}.
The \emph{facet graph} of $K$ has the facets of $K$ as its vertices, with adjacency defined by intersection in a ridge.

By~\cite[Lemma~2.1]{BD}, the facet graph of a normal pseudomanifold is connected.
Let $\eta$ be a face of a normal pseudomanifold $K$ with $\dim\operatorname{lk}_K(\eta)\geq1$.
Applying this result to $\operatorname{lk}_K(\eta)$, we see that any two facets of $K$ containing $\eta$ can be joined by a sequence of facets whose consecutive members intersect in ridges containing $\eta$.

Throughout this paper, all chains have coefficients in $\mathbb F_2$.
A \emph{$k$-chain} is a formal sum of $k$-faces with coefficients in $\mathbb F_2$.
The \emph{support} of a chain is the set of faces with nonzero coefficients.
A chain is called a \emph{subchain} of another chain if its support is contained in that of the latter.
For a $k$-face $F$ with $k\geq1$, define
\[
\partial F=\sum_{v\in F}(F\setminus\{v\}).
\]
The boundary operator $\partial$ extends
linearly to chains over $\mathbb F_2$.
Thus, for a pure $k$-dimensional simplicial
complex $K$ identified with its set of facets,
the support of $\partial K$ consists of all
$(k-1)$-faces contained in an odd number of
facets of $K$.
We use the augmented simplicial chain complex over $\mathbb F_2$,
with $\partial\{v\}=[\varnothing]$ (the basis $(-1)$-face)
and $\partial[\varnothing]=0$.
In particular, $\partial^2=0$.
When a nonzero chain is regarded as a simplicial complex,
it means the complex generated by its support.
For a simplex on a vertex set $F$, the notation $\partial F$
denotes either its boundary complex or the sum of the facets
of that boundary complex, according to the context.
A face $F$ occurring in a sum of chains denotes the
corresponding basis element.
Since the coefficients are in $\mathbb F_2$, addition of chains corresponds to the symmetric difference of their supports. 
We identify a nonzero chain with the simplicial complex generated by its support whenever no confusion can arise. 
If $x$ is a vertex not belonging to any face in the support of a chain $C$, then $x*C$ denotes the chain obtained by adjoining $x$ to each face in the support of $C$. 

For a cs complex, the involution on faces extends linearly to chains.
For a pure simplicial complex $K$, let $\Omega_K$ denote the sum of its facets.
By Lemma~\ref{lem:normal-circuit}, $\Omega_K$ is a simplicial circuit whenever $K$ is a positive-dimensional normal pseudomanifold.

A set $F\subseteq V(K)$ is called a \emph{missing face} of $K$ if $F$ is not a face of $K$ but every proper subset of $F$ is a face of $K$.
A \emph{missing facet} of $K$ is a missing face of size $1+\dim K$.
A set of vertices of a graph $G$ is called a \emph{clique} if any two distinct vertices in the set are adjacent in $G$.
For $F\subseteq V(G)$, let $G-F$ denote the graph obtained from $G$ by deleting the vertices in $F$ and all edges incident with them.
A set $F\subseteq V(G)$ is called a \emph{vertex separator} of $G$ if it separates two vertices of $G-F$.
A graph $G$ is called \emph{$k$-connected} if $|V(G)|>k$ and $G-F$ is connected for every $F\subseteq V(G)$ with $|F|<k$.
For a vertex $v$ of a simplicial complex $K$, let $\deg_K(v)$ denote its degree in $G(K)$.
Clearly, $\deg_K(v)=f_0(\operatorname{lk}_K(v))$.

Since our simplicial complexes contain no repeated facets, all simplicial circuits considered in this paper are non-trivial in the sense of~\cite[Section~3.1]{CJT24}.
In the following lemma, intersections and symmetric differences are taken on the sets of facets.

\begin{lemma}[{\cite[Lemma~3.7]{CJT24}}]\label{lem:circuit-separator}
Let $K$ be a non-trivial simplicial $(d-1)$-circuit with $d\geq3$.
\begin{itemize}
\item[(a)] $G(K)$ is $d$-connected.
\item[(b)] If $F$ is a $d$-vertex separator of $G(K)$ then $F$ is a non-facial $d$-clique of $G(K)$ and there are simplicial $(d-1)$-circuits $K'$ and $K''$ such that $K'\cap K''=\{F\}$ and $K=K'\triangle K''$.
\end{itemize}
\end{lemma}

Let $K$ be as in Lemma~\ref{lem:circuit-separator} and let $F$ be a $d$-vertex separator of $G(K)$.
It follows from the proof of~\cite[Lemma~3.7]{CJT24} that $F$ is a missing facet of $K$.
Partition the components of $G(K)-F$ into two nonempty classes.
Since $F\notin K$ and each facet is a clique, the vertices of each facet outside $F$ lie in a single component.
Let $A$ and $B$ be the resulting facet chains.
Both are nonzero and $A+B=\Omega_K$, so $\partial A=\partial B\ne0$ by the minimality of $\Omega_K$.
Every ridge with a vertex outside $F$ has all its incident facets on the same side, so this common boundary is supported on $F$.
Since $\partial^2=0$, it is a top-dimensional cycle on the boundary of the simplex on $F$.
By Lemma~\ref{lem:normal-circuit}, the unique nonzero such cycle over $\mathbb F_2$ is $\partial F$.
Thus $\partial A=\partial B=\partial F$, and both $A+F$ and $B+F$ are cycles.
If $Z$ were a nonzero proper subcycle of $A+F$, then either $Z$ or $(A+F)+Z$ would be a nonzero cycle supported on $A$, contradicting the minimality of $\Omega_K$.
The same argument applies to $B+F$, so both capped chains are simplicial $(d-1)$-circuits.

For $W\subseteq V(K)$, the \emph{induced subcomplex} of $K$ on $W$ is the collection of all faces of $K$ contained in $W$ (see~\cite[Section~2]{BD}).

\begin{lemma}\label{lem:cap}
Let $K$ be a normal $(d-1)$-pseudomanifold with $d\geq3$ and let $F$ be a $d$-vertex separator of $G(K)$.
Then $G(K)-F$ has exactly two connected components, and the complexes obtained by adding $F$ as a facet on each side are normal $(d-1)$-pseudomanifolds.
\end{lemma}

\begin{proof}
By Lemmas~\ref{lem:normal-circuit} and~\ref{lem:circuit-separator} and the observation following the latter, $F$ is a missing facet of $K$.
Thus $\partial F$ is a $(d-2)$-dimensional normal pseudomanifold and an induced subcomplex of $K$.
It follows from~\cite[Lemma~3.1(b)]{BD} that $G(K)-F$ has at most two connected components.
Since $F$ is a vertex separator, $G(K)-F$ has exactly two connected components.

Let $A$ and $B$ be the facet chains on the two sides of $F$.
By the observation following Lemma~\ref{lem:circuit-separator}, $\partial A=\partial B=\partial F$, and both $A+F$ and $B+F$ are simplicial $(d-1)$-circuits.

Let $K'$ denote either of the complexes $A+F$ and $B+F$.
Each ridge of $K'$ not contained in $F$ belongs to two facets of $K'$.
For each ridge $R\subset F$, the identities
$\partial A=\partial B=\partial F$ imply that $R$ lies in an odd number of facets on each side. Since $R$ lies in exactly two facets of $K$, it lies in exactly one on each side. 
After $F$ is added, $R$ therefore lies in exactly two facets of $K'$.
Thus $K'$ is a weak pseudomanifold.

Let $\eta\in K'$ with $|\eta|\leq d-2$.
If $\eta\not\subseteq F$, then $\operatorname{lk}_{K'}(\eta)=\operatorname{lk}_K(\eta)$ and hence $\operatorname{lk}_{K'}(\eta)$ is connected.

Suppose that $\eta\subseteq F$.
Since $F$ is a facet of $K'$, the set $F\setminus\eta$ is a face of $\operatorname{lk}_{K'}(\eta)$.
For any vertex $x\in V(\operatorname{lk}_{K'}(\eta))\setminus F$, the connectivity of $\operatorname{lk}_K(\eta)$ gives a path from $x$ to $F\setminus\eta$.
Choose such a path meeting $F\setminus\eta$ only at its last vertex.
Since no edge joins the two components of $G(K)-F$, every vertex of this path outside $F$ belongs to the chosen component.
Each edge of the path, together with $\eta$, is contained in an original facet on the chosen side.
Thus the path lies in $\operatorname{lk}_{K'}(\eta)$,
which is therefore connected. 
Therefore $K'$ is a normal $(d-1)$-pseudomanifold.
\end{proof}
We need the following two lemmas of Bagchi and Datta~\cite{BD}.

\begin{lemma}[{\cite[Lemma~4.3]{BD}}]\label{lem:stacked-vertices}
Let $K$ be a normal $(d-1)$-pseudomanifold with $d\geq3$.
\begin{itemize}
\item[(a)] Unless $K$ is the boundary of a $d$-simplex, its vertices of degree $d$ are pairwise nonadjacent.
\item[(b)] If $K$ is a stacked $(d-1)$-sphere, it has at least two vertices of degree $d$.
\end{itemize}
\end{lemma}

\begin{lemma}[{\cite[Lemma~4.4]{BD}}]\label{lem:stacked-subdivision}
Let $K_1$ and $K_2$ be $(d-1)$-dimensional normal pseudomanifolds.
Suppose that $K_2$ is obtained from $K_1$ by a stellar subdivision of a facet.
Then $K_1$ and $K_2$ are either both stacked spheres or neither is a stacked sphere.
\end{lemma}

Let $K$ be a normal $(d-1)$-pseudomanifold other than the boundary of a $d$-simplex, where $d\geq3$, and let $v$ be a vertex of degree $d$.
Put $F=V(\operatorname{lk}_K(v))$.
By~\cite[Section~2]{BD}, we have $f_0(K)\geq d+2$ and $\operatorname{lk}_K(v)=\partial F$.
Hence $F$ is a $d$-vertex separator of $G(K)$.
By Lemma~\ref{lem:cap}, removing $v$ and adding $F$ as a facet yields a normal $(d-1)$-pseudomanifold.
This operation is called \emph{collapsing} $v$ and is the inverse of stellar subdivision at a facet (see~\cite[Section~4]{BD}).

The following proposition is motivated by~\cite[Lemma~4.2]{KNNZ}.

\begin{proposition}\label{prop:core}
Let $\Delta$ be as in Theorem~\ref{thm:main} with $g_2(\Delta)=b_d$.
Then $\Delta$ can be obtained by symmetric stackings from a cs normal $(d-1)$-pseudomanifold $D$ with $g_2(D)=b_d$ whose graph is $(d+1)$-connected.
\end{proposition}

\begin{proof}
If $G(\Delta)$ is $(d+1)$-connected, take $D=\Delta$.
Otherwise, since $G(\Delta)$ is $d$-connected and $f_0(\Delta)\geq2d$, there exists a $d$-vertex separator $F$ of $G(\Delta)$.
By Lemma~\ref{lem:circuit-separator} and the observation following it, $F$ is a missing facet of $\Delta$.
Since $F$ is a clique, we have $F\cap\bar F=\varnothing$.
By Lemma~\ref{lem:cap}, $G(\Delta)-F$ has exactly two connected components.
Let $A$ be the vertex set of the component not containing $\bar F$.
Similarly, $\bar A$ is the vertex set of the component of $G(\Delta)-\bar F$ not containing $F$.
Since $G(\Delta)$ is connected and $F$ is a clique, the subgraph induced by $A\cup F$ is connected.
Moreover, $(A\cup F)\cap\bar F=\varnothing$.
Thus $A\cup F$ is contained in the component of $G(\Delta)-\bar F$ containing $F$.
It follows that $A\cap\bar A=\varnothing$ and no edge joins a vertex of $A$ to a vertex of $\bar A$.

By Lemma~\ref{lem:cap}, cutting along $F$ and adding $F$ as a facet on each side yields two normal pseudomanifolds.
Let $P$ be the resulting complex with vertex set $A\cup F$.
The graph of the other capped complex is $G(\Delta)-A$,
since adding the facet $F$ introduces no edges.
This graph contains $\bar A$ and $F$, and every path in it
from $\bar A$ to $F$ meets $\bar F$.
Thus $\bar F$ is still a $d$-vertex separator.
Applying Lemma~\ref{lem:cap} again yields two normal pseudomanifolds $\bar P$ and $D$.
The facets of $D$ are $F$, $\bar F$ and the facets of $\Delta$ disjoint from $A\cup\bar A$.
Hence $D$ is cs.

Note that $P$ and $\bar P$ are disjoint and that they meet $D$ precisely in the simplices on $F$ and $\bar F$, respectively.
The addition of these facets introduces no new vertices or edges.
Thus
\[
\begin{aligned}
f_0(\Delta)&=f_0(D)+2f_0(P)-2d,\\
f_1(\Delta)&=f_1(D)+2f_1(P)-2\binom{d}{2}.
\end{aligned}
\]
By~\eqref{eq:gdef}, we have
\[
b_d=g_2(\Delta)=g_2(D)+2g_2(P)\geq b_d,
\]
where the inequality follows from Theorem~\ref{thm:cs-lower-bound} and Lemmas~\ref{lem:normal-circuit} and~\ref{lem:ordinary-bound}.
It follows that
$
g_2(D)=b_d, g_2(P)=0.
$
Since $d\geq4$, Lemma~\ref{lem:ordinary-bound} implies that $P$ is a stacked $(d-1)$-sphere.

If $P$ is the boundary of a $d$-simplex, no collapse is needed.
Otherwise, parts (a) and (b) of Lemma~\ref{lem:stacked-vertices} give two nonadjacent vertices of degree $d$ in $P$. Since $F$ is a clique, at least one of them lies outside $F$. 
Collapsing this vertex preserves $F$ as a facet and yields a stacked sphere by Lemma~\ref{lem:stacked-subdivision}. We repeat this step as long as the current sphere is not the boundary of a $d$-simplex.
Each collapse removes one vertex, so the process terminates at the boundary of a $d$-simplex containing $F$ as a facet.
Reversing these operations shows that $P$ can be obtained from this simplex boundary by stellar subdivisions at facets other than $F$.
Consequently, $\Delta$ can be obtained from $D$ by first starring the remaining vertex of this simplex boundary in $F$ and its antipodal vertex in $\bar F$, and then performing the corresponding stellar subdivisions in antipodal pairs.
Hence $\Delta$ can be obtained from $D$ by symmetric stackings.

Note that
\[
f_0(D)=f_0(\Delta)-2|A|<f_0(\Delta).
\]
Repeating the above procedure whenever a $d$-vertex separator exists, possibly zero times, we obtain a cs normal $(d-1)$-pseudomanifold $D$ with $g_2(D)=b_d$ such that $G(D)$ has no $d$-vertex separator.
By Lemmas~\ref{lem:normal-circuit} and~\ref{lem:circuit-separator}, $G(D)$ is $d$-connected.
Since $D$ contains two disjoint antipodal facets, we have $f_0(D)\geq2d$.
Hence $G(D)$ is $(d+1)$-connected, as desired.
\end{proof}

We need the following lemma.

\begin{lemma}\label{lem:twocaps}
Let $K$ be a normal $(d-1)$-pseudomanifold with $d\geq4$.
Suppose that $G(K)$ is $(d+1)$-connected and $g_2(K)<\binom{d+1}{2}$.
If $F_1$ and $F_2$ are disjoint missing facets of $K$, then the only $(d-1)$-cycles in $K\cup\{F_1,F_2\}$ are $0$ and $\Omega_K$.
\end{lemma}

\begin{proof}
Let $A+\varepsilon_1F_1+\varepsilon_2F_2$ be a $(d-1)$-cycle, where $A$ is a subchain of $\Omega_K$ and $\varepsilon_1,\varepsilon_2\in\mathbb F_2$.
Then
\[
\partial A=\varepsilon_1\partial F_1+\varepsilon_2\partial F_2.
\]
If $\varepsilon_1=\varepsilon_2=0$, then $A=0$ or $A=\Omega_K$ by Lemma~\ref{lem:normal-circuit}.

Suppose that at least one of $\varepsilon_1$ and $\varepsilon_2$ is nonzero.
Let $B=\Omega_K+A$.
Since $F_1\cap F_2=\varnothing$, we have
$
\partial A=\partial B\neq0.
$
Hence both $A$ and $B$ are nonzero proper subchains of $\Omega_K$.

Note that if a vertex or an edge $\eta$ belongs to both $A$ and $B$, then $\dim\operatorname{lk}_K(\eta)\geq1$.
By the connectivity of the facet graph of $\operatorname{lk}_K(\eta)$, there exist two facets containing $\eta$, one in $A$ and the other in $B$, whose intersection is a ridge.
This ridge belongs to $\partial A$ and contains $\eta$.

First suppose that exactly one of $\varepsilon_1$ and $\varepsilon_2$ is nonzero, say $\varepsilon_1=1$ and $\varepsilon_2=0$.
Then $\partial A=\partial F_1$.
It follows from the above observation that
$
V(A)\cap V(B)\subseteq F_1.
$
Since $F_1\notin K$, both $V(A)\setminus F_1$ and $V(B)\setminus F_1$ are nonempty.
Moreover, no edge of $K$ joins these two sets, since every edge of $K$ belongs to a facet of either $A$ or $B$.
Thus $F_1$ is a $d$-vertex separator of $G(K)$, contrary to the $(d+1)$-connectivity of $G(K)$.

It remains to consider the case $\varepsilon_1=\varepsilon_2=1$.
Let
\[
\widehat A=A+F_1+F_2,\qquad \widehat B=B+F_1+F_2.
\]
Clearly, $\partial\widehat A=\partial\widehat B=0$.
We claim that both $\widehat A$ and $\widehat B$ are simplicial $(d-1)$-circuits.
Indeed, a nonzero subcycle of either chain containing neither $F_1$ nor $F_2$ would be a proper nonzero subcycle of $\Omega_K$.
A subcycle containing exactly one of $F_1$ and $F_2$ has been excluded above.
If a proper subcycle of either chain contains both $F_1$ and $F_2$, then its complement in that chain is a nonzero subcycle containing neither of them.
This proves the claim.

By the observation above, every common vertex or edge of $A$ and $B$ lies in $F_1$ or $F_2$.
Thus $G(\widehat A)$ and $G(\widehat B)$ intersect in the two disjoint cliques on $F_1$ and $F_2$, and their union is $G(K)$.
Accounting for the $2d$ common vertices and $2\binom d2$ common edges in~\eqref{eq:gdef} gives
\[
g_2(K)=g_2(\widehat A)+g_2(\widehat B)+\binom{d+1}{2}
\geq\binom{d+1}{2}
\]
by Lemma~\ref{lem:ordinary-bound}, contrary to the hypothesis.
This completes the proof.
\end{proof}
For the remainder of this section, let $\Delta$ be as in Theorem~\ref{thm:main} with $g_2(\Delta)=b_d$ and a $(d+1)$-connected graph.
Let $v\in V(\Delta)$ and put $L=\operatorname{lk}_\Delta(v)$.
Suppose that $\tau$ is a $(d-1)$-vertex separator of $G(L)$.
Since $L$ is a normal $(d-2)$-pseudomanifold, it follows from Lemmas~\ref{lem:cap} and~\ref{lem:normal-circuit} that adding $\tau$ as a facet on each side yields two simplicial $(d-2)$-circuits $L_1$ and $L_2$ satisfying
\begin{equation}\label{eq:linkcut}
V(L_1)\cap V(L_2)=\tau,\qquad
\Omega_{L_1}+\Omega_{L_2}=\Omega_L.
\end{equation}
Note that each $L_i$ has a facet other than $\tau$.

Let $v_1,v_2,\bar v_1,\bar v_2$ be four new vertices.
Let $T$ be the simplicial complex obtained from $\Delta$ by replacing all facets containing $v$ or $\bar v$ with the facets of
\begin{equation}\label{eq:fourcones}
v_1*L_1,\quad v_2*L_2,\quad
\bar v_1*\bar L_1,\quad \bar v_2*\bar L_2.
\end{equation}
The involution on the remaining vertices of $\Delta$ is extended to $V(T)$ by pairing $v_i$ with $\bar v_i$ for $i=1,2$.
This construction adapts Swartz's operation~\cite[proof of Proposition~2.3]{Swartz}
and its centrally symmetric form in~\cite[Section~6.1]{KNNZ}.
Here we also allow $\tau\in\Delta$.
We have the following two lemmas.
\begin{lemma}\label{lem:splitcycle}
The complex $T$ is cs and $\Omega_T$ is a $(d-1)$-cycle.
Moreover,
\begin{equation}\label{eq:splitcount}
f_0(T)=f_0(\Delta)+2,\qquad f_1(T)=f_1(\Delta)+2(d-1),\qquad g_2(T)=b_d-2.
\end{equation}
\end{lemma}

\begin{proof}
For a cycle $C$ of positive dimension and a new vertex $x$, we have $\partial(x*C)=C$.
Hence~\eqref{eq:linkcut} gives
\[
\partial(v_1*\Omega_{L_1}+v_2*\Omega_{L_2})=\Omega_L=\partial(v*\Omega_L).
\]
Applying the involution gives the same identity for the antipodal cones, so $\partial\Omega_T=0$.
The involution pairs the cones in~\eqref{eq:fourcones}.
Each new facet has a single new vertex, and its old vertices form a clique in $G(\Delta)$, so $T$ is cs.

Replacing two apices by four gives $f_0(T)=f_0(\Delta)+2$.
All edges avoiding $v,\bar v$ survive, and the cliques $\tau,\bar\tau$ add no edges among the surviving vertices.
By~\eqref{eq:linkcut},
\[
f_1(T)-f_1(\Delta)
=2\bigl(f_0(L_1)+f_0(L_2)-f_0(L)\bigr)=2(d-1).
\]
Thus $g_2(T)=g_2(\Delta)+2(d-1)-2d=b_d-2$.
\end{proof}

\begin{lemma}\label{lem:splitcircuit}
The complex $T$ is a simplicial $(d-1)$-circuit.
\end{lemma}

\begin{proof}
Let $Z$ be a subcycle of $\Omega_T$.
For $i=1,2$, removing $v_i$ from the facets of $Z$ containing $v_i$ gives a subchain of $\Omega_{L_i}$.
Since $\partial Z=0$, the coefficient of every ridge containing $v_i$ in $\partial Z$ is zero.
Hence this subchain is a cycle in $L_i$.
Since $L_i$ is a simplicial circuit, either all or none of the facets of $v_i*L_i$ belong to $Z$.
The same holds for $\bar v_i*\bar L_i$.

Let $\pi:V(T)\to V(\Delta)$ be given by
\[
\pi(x)=
\begin{cases}
v,&x=v_1,v_2,\\
\bar v,&x=\bar v_1,\bar v_2,\\
x,&\text{otherwise}.
\end{cases}
\]
The map $\pi$ induces a simplicial map from $T$ to the simplex on $V(\Delta)$.
Since $\pi$ is injective on each facet of $T$, the induced map on chains satisfies
$
\partial\pi Z=\pi\partial Z=0.
$
By~\eqref{eq:linkcut} and~\eqref{eq:fourcones}, we have
\begin{equation}\label{eq:collapse}
\pi Z=A+\alpha\sigma+\beta\bar\sigma,
\end{equation}
where $A$ is a subchain of $\Omega_\Delta$, $\sigma=\{v\}\cup\tau$ and $\alpha,\beta\in\mathbb F_2$.
Note that $\sigma$ is a clique in $G(\Delta)$ since $\tau$ is a clique in $G(L)$ and $v$ is adjacent to every vertex of $\tau$.
Hence $\sigma\cap\bar\sigma=\varnothing$.

First suppose that $\tau\notin\Delta$.
Since no facet of $\Delta$ contains $\tau$ and $\tau\cap\bar\sigma=\varnothing$, the coefficient of $\tau$ in $\partial\pi Z$ is $\alpha$.
It follows that $\alpha=0$.
Similarly, $\beta=0$.

Next suppose that $\tau\in\Delta$.
Since $\tau$ is a missing facet of $L$, we have $\sigma\notin\Delta$, but every proper subset of $\sigma$ belongs to $\Delta$.
Thus $\sigma$ and $\bar\sigma$ are disjoint missing facets of $\Delta$.
Since
\[
g_2(\Delta)=b_d=\binom{d+1}{2}-2d<\binom{d+1}{2},
\]
it follows from Lemma~\ref{lem:twocaps} and~\eqref{eq:collapse} that $\alpha=\beta=0$.

In either case, $\pi Z=A$ is a subcycle of $\Omega_\Delta$.
By Lemma~\ref{lem:normal-circuit}, we have
$
A=0$ or $A=\Omega_\Delta.
$

Since $\tau$ is a missing facet of $L$, neither $\sigma$ nor $\bar\sigma$ is a facet of $\Delta$.
By~\eqref{eq:linkcut} and~\eqref{eq:fourcones}, each facet of $\Delta$ is the image of exactly one facet of $T$.
Moreover, each of the four cones contains a facet whose image is a facet of $\Delta$.
Since either all or none of the facets of each cone belong to $Z$, it follows that $Z=0$ or $Z=\Omega_T$ according as $A=0$ or $A=\Omega_\Delta$.
Therefore $T$ is a simplicial $(d-1)$-circuit.
\end{proof}

By Lemmas~\ref{lem:splitcycle} and~\ref{lem:splitcircuit}, $T$ is a cs simplicial $(d-1)$-circuit with $g_2(T)=b_d-2$, which contradicts Theorem~\ref{thm:cs-lower-bound}.
Thus we have the following corollary.

\begin{corollary}\label{cor:nolinkcut}
Let $\Delta$ be as in Theorem~\ref{thm:main} with $g_2(\Delta)=b_d$.
If $G(\Delta)$ is $(d+1)$-connected, then the graph of each vertex link of $\Delta$ has no $(d-1)$-vertex separator.
\end{corollary}

\section{Proof of  Theorem~\ref{thm:main}}\label{sec:classification}

By Proposition~\ref{prop:core}, it suffices to consider a cs normal $(d-1)$-pseudomanifold $\Delta$ with $g_2(\Delta)=b_d$ and a $(d+1)$-connected graph.

First suppose that $d\geq5$.
By~\eqref{eq:edgecount}, the average degree of $G(\Delta)$ is
\[
\frac{2f_1(\Delta)}{f_0(\Delta)}=2d-\frac{4d}{f_0(\Delta)}<2d.
\]
Hence there exists a vertex $v$ of $\Delta$ such that $\deg_\Delta(v)\leq2d-1$.
Let $L=\operatorname{lk}_\Delta(v)$ and let $c$ denote the number of antipodal pairs in $V(L)$.
Let $u$ be the number of vertices $x\in V(L)$ with $\bar x\notin V(L)$.
Then
\[
f_0(L)=2c+u=\deg_\Delta(v)\leq2d-1.
\]
\begin{lemma}\label{lem:smalllink}
Let $L$, $c$ and $u$ be as above.
Then $c=d-1$ and $u=0$.
\end{lemma}

\begin{proof}
Since $G(\Delta)$ is $(d+1)$-connected, we have $f_0(L)=\deg_\Delta(v)\geq d+1$.
By Lemmas~\ref{lem:normal-circuit} and~\ref{lem:circuit-separator}, $G(L)$ is $(d-1)$-connected.
Moreover, by Corollary~\ref{cor:nolinkcut}, $G(L)$ has no $(d-1)$-vertex separator.
Hence $G(L)$ is $d$-connected, and so
\begin{equation}\label{eq:linkdegree}
\deg_L(x)\geq d\qquad(x\in V(L)).
\end{equation}

Since $2c+u\leq2d-1$, we have $c\leq d-1$.
It follows from Proposition~\ref{prop:gap} that $c=0$ or $c=d-1$.
If $c=0$, then $g_2(L)=0$ by the same proposition.
Since $\dim L=d-2\geq3$, Lemma~\ref{lem:ordinary-bound} implies that $L$ is a stacked $(d-2)$-sphere.
By Lemma~\ref{lem:stacked-vertices}, $L$ has a vertex of degree $d-1$, contrary to~\eqref{eq:linkdegree}.
Thus $c=d-1$, and hence $u\leq1$.

Suppose that $u=1$ and let $y$ be the unique vertex of $L$ with $\bar y\notin V(L)$.
For any vertex $x\in V(L)\setminus\{y\}$, we have
$
\operatorname{lk}_L(x)=\operatorname{lk}_\Delta(\{v,x\}).
$
Since neither $x$ nor $\bar x$ belongs to $\operatorname{lk}_L(x)$, its vertex set contains at most $d-2$ antipodal pairs.
Moreover, $\dim\operatorname{lk}_L(x)=d-3$ and $d-2\geq3$.
By Proposition~\ref{prop:gap}, the number of these pairs is either zero or $d-2$.
If it is zero, then $x$ is adjacent to at most one vertex from each of the other $d-2$ antipodal pairs and possibly to $y$.
Thus $\deg_L(x)\leq d-1$, contrary to~\eqref{eq:linkdegree}.

Hence $\operatorname{lk}_L(x)$ contains all the other $d-2$ antipodal pairs.
It follows that any two vertices of $V(L)\setminus\{y\}$ from distinct antipodal pairs are adjacent in $L$.
For each paired vertex $x$, both $x$ and $\bar x$ belong to $L$, so $vx$ and $v\bar x$ are edges of $\Delta$.
Applying the involution to $v\bar x$ gives the edge $\bar v x$.
The edges between distinct pairs in $L$ and the edges from $v,\bar v$ to the paired vertices thus form a copy of $G(\partial\Cross{d})$ with $4\binom{d-1}{2}+4(d-1)=2d(d-1)$ edges.

Let $H$ be the cs subgraph obtained from this subgraph by adding $y$, $\bar y$, the edge $vy$, all edges incident with $y$ in $G(L)$, and their antipodal edges.
Then
\[
f_0(H)=2d+2,\qquad f_1(H)=2d(d-1)+2(\deg_L(y)+1).
\]
By Lemma~\ref{lem:sparsity}, we have
\[
2d(d-1)+2(\deg_L(y)+1)\leq d(2d+2)-2d.
\]
Hence $\deg_L(y)\leq d-1$, contrary to~\eqref{eq:linkdegree}.
Thus $u=0$.
\end{proof}

\begin{proposition}\label{prop:highcore}
Let $\Delta$ be a cs normal $(d-1)$-pseudomanifold with $d\geq5$ and $g_2(\Delta)=b_d$.
If $G(\Delta)$ is $(d+1)$-connected, then $\Delta\cong\partial\Cross{d}$ by an isomorphism preserving the given involution.
\end{proposition}

\begin{proof}
Choose $v$ and $L=\operatorname{lk}_\Delta(v)$ as above.
By Lemma~\ref{lem:smalllink}, $V(L)$ consists of $d-1$ antipodal pairs, and each facet contains exactly one vertex from each pair.
Each ridge lies in exactly two facets, so for $x$ in a facet $F$, the other facet containing $F\setminus\{x\}$ must be $(F\setminus\{x\})\cup\{\bar x\}$.
Repeating these exchanges gives all $2^{d-1}$ choices, so $L=\bar L\cong\partial\Cross{d-1}$ with the given pairing.

The two cones $v*L$ and $\bar v*L$ give a nonzero subchain $v*\Omega_L+\bar v*\Omega_L$ of $\Omega_\Delta$ with boundary $\Omega_L+\Omega_L=0$.
By Lemma~\ref{lem:normal-circuit}, this subchain equals $\Omega_\Delta$.
Hence $\Delta=(v*L)\cup(\bar v*L)\cong\partial\Cross{d}$, with $v,\bar v$ forming the remaining antipodal pair.
\end{proof}

We now consider the case $d=4$.
We first recall the following relative lower bound theorem.

\begin{lemma}[{\cite[Lemma~4.8]{BS}}]\label{lem:relative-bound}
Let $K$ be a normal $(d-1)$-pseudomanifold with $d\geq4$ and let $\sigma$ be a face of $K$ of codimension at least three.
Then
\[
g_2(K)\geq g_2(\operatorname{st}_K(\sigma))=g_2(\operatorname{lk}_K(\sigma)).
\]
\end{lemma}

The boundary complex of a simplicial polytope is called a \emph{polytopal sphere} (see~\cite[Section~2.1]{Zheng}).
The \emph{connected sum} of two simplicial spheres of the same dimension is obtained by identifying a facet of one sphere with a facet of the other and removing the common facet but retaining its boundary (see~\cite[Section~2.1]{KNNZ}).
Recall that the \emph{stellar subdivision} of a simplicial complex $K$ at a nonempty face $F$ is obtained by removing all faces containing $F$ and adjoining the complex
$
x*\partial F*\operatorname{lk}_K(F),
$
where $x$ is a new vertex (see~\cite[Section~3]{Zheng}).
The case $d=4$ of~\cite[Corollary~5.5]{Zheng}, together with~\cite[Theorem~5.4]{Zheng}, gives the following result.

\begin{lemma}\label{lem:zheng-three}
Let $K$ be a connected homology $3$-manifold without boundary with $g_2(K)=2$.
Then $K$ is either the connected sum of two polytopal $3$-spheres with $g_2=1$ or is obtained by stacking over one of the following complexes.
\begin{enumerate}
\item The boundary complex of the $4$-dimensional cross-polytope.
\item The stellar subdivision of a $3$-sphere with $g_2=1$ at a ridge.
\end{enumerate}
\end{lemma}

\begin{proposition}\label{prop:fourcore}
Let $\Delta$ be a cs normal $3$-pseudomanifold with $g_2(\Delta)=2$.
If $G(\Delta)$ is $5$-connected, then $\Delta\cong\partial\Cross{4}$ by an isomorphism preserving the given involution.
\end{proposition}

\begin{proof}
Let $w\in V(\Delta)$ and put $M=\operatorname{lk}_\Delta(w)$.
Since $M$ is a normal $2$-pseudomanifold, it is a connected closed triangulated surface (see~\cite[proof of Lemma~7.1]{BD}).
By Lemma~\ref{lem:relative-bound}, we have $g_2(M)\leq2$.
Since $3f_2(M)=2f_1(M)$, it follows that
\[
\begin{aligned}
g_2(M)
&=f_1(M)-3f_0(M)+6\\
&=6-3\bigl(f_0(M)-f_1(M)+f_2(M)\bigr)\\
&=3(2-\chi(M)),
\end{aligned}
\]
where $\chi(M)=f_0(M)-f_1(M)+f_2(M)$ is the \emph{Euler characteristic} of $M$.
Since $g_2(M)\leq2$, we have $\chi(M)\geq4/3$.
It follows from the classification of closed surfaces that $\chi(M)=2$ and $M$ is a triangulated $2$-sphere (see~\cite{Massey}).
Thus every vertex link of $\Delta$ is a triangulated $2$-sphere, and $\Delta$ is a connected homology $3$-manifold without boundary.

We now apply Lemma~\ref{lem:zheng-three}.
Since $G(\Delta)$ is $5$-connected, $\Delta$ cannot be the connected sum of two $3$-spheres, as the common missing facet would be a $4$-vertex separator.
Moreover, $\Delta$ cannot be obtained by a nonempty sequence of facet stackings, since the last vertex added would have degree four.

Suppose that $\Delta$ is obtained from a $3$-sphere $K$ with $g_2(K)=1$ by stellar subdivision at a ridge $F$.
Let $x$ be the new vertex.
By the definition of stellar subdivision, we have
$
\operatorname{lk}_\Delta(x)=\partial F*\operatorname{lk}_K(F).
$
Since $F$ belongs to exactly two facets of $K$, its link consists of two isolated vertices.
Hence $F$ is a $3$-vertex separator of $G(\operatorname{lk}_\Delta(x))$, contrary to Corollary~\ref{cor:nolinkcut}.

Therefore $\Delta\cong\partial\Cross{4}$.
Since each vertex of $G(\partial\Cross{4})$ has exactly one other vertex to which it is not adjacent, the isomorphism preserves the given involution.
\end{proof}
We are now in a position to prove Theorem~\ref{thm:main}.

\begin{proof}[Proof of Theorem~\ref{thm:main}]
Suppose that $g_2(\Delta)=b_d$.
By Proposition~\ref{prop:core}, $\Delta$ can be obtained by symmetric stackings from a cs normal $(d-1)$-pseudomanifold $D$ with $g_2(D)=b_d$ and a $(d+1)$-connected graph.
By Propositions~\ref{prop:highcore} and~\ref{prop:fourcore}, we have $D\cong\partial\Cross{d}$ by an isomorphism preserving the given involution.
Thus $\Delta$ can be obtained from $\partial\Cross{d}$ by symmetric stackings.

Conversely, note that
\[
f_0(\partial\Cross{d})=2d,\qquad f_1(\partial\Cross{d})=2d(d-1).
\]
It follows from~\eqref{eq:gdef} that $g_2(\partial\Cross{d})=b_d$.
A symmetric stacking increases the number of vertices by two and the number of edges by $2d$, and hence preserves $g_2$.
Thus $g_2(\Delta)=b_d$.

Moreover, a symmetric stacking on a cs simplicial polytope can be realised by adding two antipodal vertices beyond the corresponding facets and sufficiently close to their relative interiors (see~\cite[Section~1]{KNNZ}).
Hence every complex obtained from $\partial\Cross{d}$ by symmetric stackings is the boundary complex of a cs simplicial $d$-polytope, with the given involution induced by central symmetry.
This completes the proof.
\end{proof}

\section*{Declaration of Generative AI}
The authors used Generative AI to assist with research and writing.
They verified all arguments and results and take full
responsibility for the manuscript.

\end{document}